\documentclass[11pt,reqno]{amsart}
\usepackage{mathrsfs}
\usepackage[colorlinks=true,linkcolor=blue,citecolor=blue,urlcolor=blue]{hyperref}
\usepackage{amsfonts}
\usepackage{amsmath}
\usepackage{amssymb}
\usepackage{multicol}
\usepackage{stmaryrd}
\usepackage{cite}
\usepackage{epsfig}
\usepackage{color}
\usepackage{graphics}
\usepackage{graphicx}
\usepackage{epstopdf}
\allowdisplaybreaks

\usepackage{makecell}
\usepackage{hyperref}
\usepackage{enumitem}
\makeatletter

\newcommand{\R}{\mathbb{R}}

\newcommand{\cuad}{{\sqcap\kern-.68em\sqcup}}

\numberwithin{equation}{section}
\newtheorem{theorem}{Theorem}[section]
\newtheorem{lemma}{Lemma}[section]

\newtheorem{remark}[theorem]{Remark}
\newtheorem{proposition}[theorem]{Proposition}

\begin{document}

\title[Sharp transition ]
{On sharp transition of bistable porous medium equations}
\author[Y. Du, L. Gao, X. Zhang ]{Yihong Du$^\ddag$, Lingbang Gao$^\dag$ and Xiaoyan Zhang$^\dag$}
	\thanks{\hspace{-.5cm}
		\mbox{\ \ $^{\dag}$} School of Mathematics, Shandong University, Jinan, China.
		\\
		\mbox{\ \ $^\ddag$} School of Science and Technology, University of New England, Armidale, NSW 2351, Australia.
		\\
		\mbox{\small \ \  \ } Emails:  ydu@une.edu.au (Du),\  lingbang\_gao@mail.sdu.edu.cn (Gao), \ zxysd@sdu.edu.cn (Zhang)}
	\thanks{ 
		 Y. Du  was supported by the Australian Research Council, and X. Zhang was supported by  the Natural Science Foundation of Shandong Province (No. ZR2021MA062).}

\date{\today}

\begin{abstract} For bistable reaction-diffusion equations on the real line $\R$, it is well known from the work of Zlato\v{s} \cite{Zlatos2006}, and Du and Matano \cite{DuMatano2010},
that there is a sharp transition of long-time behaviour of the solution when its initial value is varied over  suitably ordered family of compactly supported nonnegative functions.
For the corresponding bistable porous medium equation, due to the degeneracy of the diffusion term, whether such a sharp transition still holds has not been determined. This problem was recently investigated by
  Lou and Zhou~\cite{LZ}, who obtained several important results. But  the sharp transition question remains open. We show by a counterexample that the sharp transition result of \cite{DuMatano2010} does not extend to the bistable porous medium equation,  and prove that sharp transition  holds for this case if an extra ordering condition is assumed for the initial function family.  Furthermore,  under a growth condition on the reaction term, we find criteria that determine whether the critical value governing sharp transition is finite.
  \bigskip
  
  \noindent{\bf Key words:} Bistable nonlinearity, porous medium equation, sharp transition.
  \medskip
  
  \noindent{\bf Mathematics Subject Classification:} 35K65 (primary); 35K57, 35B40, 35K15 (secondary).
  
\end{abstract}

\maketitle

\section{Introduction}

We are interested in the long-time dynamics of the following porous medium equation with a bistable reaction term:
\begin{equation}\label{eq:pme}
\begin{cases}
 u_t=(u^m)_{xx}+f(u), & x\in\R,\ t>0,\\
 u(0,x)=u_0(x), & x\in\R.
\end{cases}
\end{equation}
Here $m>1$ is a constant, and $f\in C^2([0,\infty))$ is a bistable reaction term satisfying 
\begin{equation}\label{eq:bistable}
\begin{cases}
f(0)=f(\theta)=f(1)=0,\quad 0<\theta<1,\quad f'(0)<0,\quad f'(1)<0,\\
f<0\text{ on }(0,\theta)\cup(1,\infty),\quad
f>0\text{ on }(\theta,1),\quad \int_0^1 f(s)\,\mathrm{d}s>0.
\end{cases}
\end{equation}
Following Lou and Zhou \cite{LZ}, we assume that the initial function $u_0$ belongs to
\[
\begin{aligned}
\mathcal I_0:=\ &\{\phi\in C(\R): 0\leq \phi\not\equiv 0,\ \phi \mbox{ is compactly supported and}\\
&\hspace{2.2cm}  \phi>0 \mbox{ on a finite number of open intervals}\}.
\end{aligned}
\]

We will focus on the change of dynamical behaviour of \eqref{eq:pme} as  the initial function $u_0(x)$ is varied in $\mathcal I_0$. Such a problem was recently studied by Lou and Zhou in \cite{LZ}, but the sharp transition question was left open. We aim to obtain a satisfactory answer to this question.

When $m=1$, \eqref{eq:pme} reduces to the classical reaction-diffusion equation with a bistable nonlinearity, and its long-time behavior  has been extensively studied; see, for example,  \cite{AlfaroDucrotFaye2020,AlfaroHamelRoques2024,AronsonWeinberger1978,FifeMcLeod1977,Nadin2026}. For any given compactly supported nonnegative initial function $u_0$, it is known that the solution $u(t,x)\to 0$ (called vanishing) as $t\to\infty$ if $u_0$ is small, and $u(t,x)\to 1$ (called spreading) if $u_0$ is large. 

A well-known  question asks whether vanishing and spreading are separated by a sharp threshold. For the equation $u_t=u_{xx}+f(u)$ on $\R$, Zlato\v{s} \cite{Zlatos2006} proved sharpness of transition for bistable  reactions with initial data of the form $u_0(x)=\chi_{[-l, l]}(x)$, $l>0$; he showed the existence of a critical $l^*>0$ such that vanishing happens when $l<l^*$, spreading happens when $l>l^*$, and when $l=l^*$, $u(t,x)\to\phi(x)$, where $\phi$ is a translate of the  ground state stationary solution.
 Du and Matano \cite{DuMatano2010} proved sharp transition for the same equation with more general ordered families of compactly supported initial data. For example,  if $\{\phi_\sigma\}_{\sigma>0}$ is a family of functions satisfying  the following conditions:
\begin{enumerate}
\item[\textup{($\Phi_1$)}]\phantomsection
\begingroup
\expandafter\def\csname @currentlabel\endcsname{\ensuremath{\Phi_1}}\label{eq:Phi1}\endgroup
for every $\sigma>0$, $\phi_\sigma\in \mathcal I_0$,  and $\sigma\mapsto\phi_\sigma$ is continuous in $L^\infty(\R)$,
\item[\textup{($\Phi_2$)}]\phantomsection
\begingroup
\expandafter\def\csname @currentlabel\endcsname{\ensuremath{\Phi_2}}\label{eq:Phi2}\endgroup
$0<\sigma_1<\sigma_2$ implies $\phi_{\sigma_1}\le\phi_{\sigma_2}$ and $\phi_{\sigma_1}\not\equiv\phi_{\sigma_2}$,
\item[\textup{($\Phi_3$)}]\phantomsection
\begingroup
\expandafter\def\csname @currentlabel\endcsname{\ensuremath{\Phi_3}}\label{eq:Phi3}\endgroup
$\|\phi_\sigma\|_\infty\to0$ as $\sigma\downarrow0$,
\end{enumerate}
and if $u^\sigma(t,x)$ is the solution of \eqref{eq:pme} with $m=1$, $f$ satisfying \eqref{eq:bistable} and $u_0=\phi_\sigma$, then
 it follows from \cite{DuMatano2010} that either $u^\sigma(t,\cdot)\to0$ uniformly in $\R$ for every $\sigma>0$, or there exists $0<\sigma_*<\infty$ such that, as $t\to\infty$,
 \begin{equation}\label{rd-sharp}
 u^\sigma(t,\cdot)\to\begin{cases} 0 \mbox{ uniformly in $\R$} &\mbox{ if $0<\sigma<\sigma_*$,}\\
 \phi \mbox{ uniformly in $\R$} & \mbox{ if } \sigma=\sigma_*,\\
  1 \mbox{ locally uniformly in $\R$} &\mbox{ if }
 \sigma>\sigma_*.
 \end{cases}
 \end{equation}
Similar sharp transition result was proved 
 by Du and Lou \cite{DuLou2015}  for the corresponding free boundary problem with a bistable reaction term and Stefan type boundary conditions. Chen, Lou, Zhou and Giletti \cite{ChenLouZhouGiletti2016} proved sharp transition for the bistable equation on the half-line with a Robin boundary condition. See also Polacik \cite{Polacik2011} for related results in high space dimensions.
 
 For the reaction-diffusion equation $u_t=u_{xx}+f(u)$ on $\R$, similar sharp transition was also shown to  hold when $f(u)$ is of combustion type (\!\cite{Zlatos2006, DuMatano2010}), which positively answers a question of Kanel' \cite{Kanel1964}.
Lou and Zhou \cite[Theorem~1.5]{LZ} proved that, for combustion type of $f(u)$,  this sharp transition result  extends to the corresponding porous medium equation \eqref{eq:pme}.
 
\medskip

It is  natural to ask whether the above sharp transition result \eqref{rd-sharp} also extends to \eqref{eq:pme} with a bistable type of reaction term $f(u)$.

\medskip

For this question, Lou and Zhou \cite{LZ}  proved the following ``weaker" result:
\begin{proposition}[Lou--Zhou {\cite[Theorem~1.6]{LZ}}]
\label{prop:trichotomy}
Let $u^\sigma$ solve \eqref{eq:pme} with $u_0=\phi_\sigma$, where $\{\phi_\sigma\}_{\sigma>0}$ satisfies \eqref{eq:Phi1}--\eqref{eq:Phi3}. 
Then either $u^\sigma(t,\cdot)\to0$ uniformly in $\R$ for every $\sigma>0$, or there exist $0<\sigma_*\le\sigma^*\le\infty$, with $\sigma_*<\infty$, such that the following hold:
\begin{enumerate}
\item[\textup{(i)}] \textbf{\upshape Vanishing:}
$u^\sigma(t,\cdot)\to0$ uniformly in $\R$ when $0<\sigma<\sigma_*$,
\item[\textup{(ii)}] \textbf{\upshape Transition:}
$u^\sigma(t,\cdot)\to Q_\sigma$ uniformly in $\R$ when $\sigma_*\le\sigma\le\sigma^*$,
\item[\textup{(iii)}] \textbf{\upshape Spreading:}
$u^\sigma(t,\cdot)\to1$ locally uniformly in $\R$ when $\sigma>\sigma^* $.
\end{enumerate}
Here $\sigma^*=\infty$ is possible, and if such a case occurs, we understand that case {\rm (iii)} does not happen and {\rm (ii)} holds for all $\sigma\geq \sigma_*$. Moreover, each $Q_\sigma$ is a finite sum of translates of the compactly supported symmetric Type~II ground state solution of~\cite{LZ} \footnote{See \eqref{eq:pulse} below for its definition.}.
\end{proposition}

Proposition~\ref{prop:trichotomy} leaves open whether $\sigma_*=\sigma^*$. In \cite[Lemma~6.3]{LZ}, several sufficient conditions are given for $\sigma_*=\sigma^*$ to hold, but a satisfactory answer to this question remains to be found.

\medskip

In this paper, we show by a counter-example that \eqref{eq:Phi1}--\eqref{eq:Phi3}  are not enough to guarantee $\sigma_*=\sigma^*$, which indicates that the conclusions in Proposition \ref{prop:trichotomy} are actually the best possible under the given conditions. Our counter-example  also  disproves the conjecture in  \cite[Remark~6.4]{LZ}. 

Moreover, we show that the expected sharp transition $\sigma_*=\sigma^*$ does hold if we additionally assume  the following condition:
 \begin{enumerate}
\item[\textup{($\Phi_4$)}]\phantomsection
\begingroup
\expandafter\def\csname @currentlabel\endcsname{\ensuremath{\Phi_4}}\label{eq:Phi4}\endgroup
{\small $\mbox{If $0<\sigma_1<\sigma_2$ then for every connected component $D$ of the positivity set $\{\phi_{\sigma_1}>0\}$,
  $\phi_{\sigma_1}|_D\not\equiv \phi_{\sigma_2}|_D$.}$}
\end{enumerate}
 
 \medskip

The following theorem is our first main result.

\begin{theorem}\label{thm:sharp}
Let $u^\sigma$ solve \eqref{eq:pme} with $u_0=\phi_\sigma$, where $\{\phi_\sigma\}_{\sigma>0}$ satisfies $(\Phi_1)$--$(\Phi_4)$.
Then as $t\to\infty$, either $u^\sigma(t,\cdot)\to0$ uniformly for every $\sigma>0$, or there exists a unique critical value $\sigma_c>0$ such that
\begin{enumerate}
\item[\textup{(i)}] 
$\sigma<\sigma_c \implies u^\sigma(t,\cdot)\to0$ uniformly,
\item[\textup{(ii)}] 
$\sigma=\sigma_c \implies u^\sigma(t,\cdot)\to Q$ uniformly,
\item[\textup{(iii)}] 
$\sigma>\sigma_c \implies u^\sigma(t,\cdot)\to1$ locally uniformly,
\end{enumerate}
where $Q$ is a finite sum of translates of the symmetric Type~II ground state solution of~\cite{LZ}.
\end{theorem}
Let us observe that if $\phi_\sigma=\sigma\phi$ for some  fixed $\phi\in \mathcal I_0$, then all the conditions in Theorem \ref{thm:sharp} are satisfied.
\medskip

Our counter-example makes use of the symmetric
 Type~II ground state solution of~\cite[Section~6.1]{LZ}, which is uniquely determined by
\begin{equation}\label{eq:pulse}
\begin{cases}
(U^m)''+f(U)=0\quad\text{in }(-L,L),\quad
\{U>0\}=(-L,L),\\
U(0)=\theta_1\in(\theta,1),\quad
U'<0\quad \mbox{ in } (0, L),\quad (U^m)'(\pm L)=0.
\end{cases}
\end{equation}
Fix $c>2L$. Since $f'(0)<0$ and $0\leq U(x)<1$, we may choose positive constants $C_0, \gamma,\delta $ such that
\begin{equation}\label{consts}
|f(U(x))|\le C_0U(x) \mbox{ for } x\in\R,\ \ f(s)\le-2\gamma s\quad\text{for }0\le s\le\delta.
\end{equation}
We then define
\begin{equation}\label{eq:counterexample-family}
\phi_\sigma(x):=\min\{\sigma,1\}U(x)
+\varepsilon\frac{\sigma}{1+\sigma}U(x-c).
\end{equation}
with
\[
\varepsilon:=\min\left\{
\frac{\delta}{\|U\|_\infty},
\left(\frac{\gamma}{C_0}\right)^{1/(m-1)}
\right\}.
\]

Since $\min\{\sigma,1\}$ is nondecreasing and $\sigma/(1+\sigma)$ is strictly increasing in $\sigma$, $\{\phi_\sigma\}_{\sigma>0}$ satisfies all the conditions in Theorem \ref{thm:sharp} except \eqref{eq:Phi4}: $\phi_{\sigma}=U$ in $(-L,L)$ for all $\sigma\geq 1$.

\begin{theorem}\label{prop:counterexample}
The solution $u^\sigma$ of \eqref{eq:pme} with $u_0=\phi_\sigma$ given by \eqref{eq:counterexample-family} satisfies 
\[\begin{cases}
\{u^\sigma(t,\cdot)>0\}=(-L,L)\cup(c-L,c+L)
\quad\text{for every }\sigma>0\text{ and }t\ge0,\\
\mbox{$u^\sigma(t,\cdot)\to U$ uniformly as $t\to\infty$ for every $\sigma\ge1$.}
\end{cases}
\]
\end{theorem}

Our next result  investigates, under the growth condition $-f(s)=O(s^m)$ as $s\to\infty$, when the  critical value $\sigma_c$ in Theorem \ref{thm:sharp} exists, according to whether $\phi_\infty:=\lim_{\sigma\to\infty}\phi_\sigma$ belongs to $L^1(\R)$. For convenience of expression,  in the case $u^\sigma\to 0$ as $t\to\infty$ for all $\sigma>0$ in Theorem \ref{thm:sharp}, we define $\sigma_c=+\infty$.

\begin{theorem}\label{thm:finiteness}
Let $u^\sigma$ solve \eqref{eq:pme} with $u_0=\phi_\sigma$, where $\{\phi_\sigma\}_{\sigma>0}$ satisfies \eqref{eq:Phi1}--\eqref{eq:Phi4}, and that $\operatorname{supp}\phi_\sigma\subset[-b,b]$ for some $b>0$ and all $\sigma>0$. Suppose that the bistable  $f(u)$ satisfies additionally 
\begin{equation}\label{eq:absorption-growth}
\limsup_{s\to\infty}\frac{-f(s)}{s^m}<\infty.
\end{equation}
Set $\phi_\infty:=\lim_{\sigma\to\infty}\phi_\sigma$. Then the following hold:
\begin{enumerate}
\item[\textup{(i)}] If $\phi_\infty\notin L^1(\R)$, then the critical value $\sigma_c<+\infty$.
\item[\textup{(ii)}] If $\phi_\infty\in L^1(\R)$, then $u^\sigma\to u^\infty$ locally uniformly on $(0,\infty)\times\R$ as $\sigma\to\infty$, where $u^\infty$ is the very weak solution\footnote{See (1.5) in \cite{LZ} for the definition.} of \eqref{eq:pme} with initial data $\phi_\infty$. Moreover,
\[
\sigma_c <+\infty \quad\Longleftrightarrow\quad
u^\infty(T,b+2L)>0\quad\text{for some }T>0,
\]
where $L$ is uniquely determined by \eqref{eq:pulse}.
\end{enumerate}
\end{theorem}

\begin{remark}
For the family $\phi_\sigma=\sigma\phi$, Lou and Zhou showed in \cite[Theorem~7.1]{LZ} that if $-f(s)\ge cs^p$ for all sufficiently large $s$, and some constants $c>0$ and $p>m$, then $\sigma_c=+\infty$ whenever the support of $\phi$ lies in a sufficiently short interval. In contrast, if instead $-f(s)=O(s^m)$ as $s\to\infty$, since $\phi_\infty\notin L^1(\R)$ for every admissible nonzero $\phi$, by Theorem~\ref{thm:finiteness} {\rm (i)}, we have $\sigma_c<+\infty$ regardless of the size of the support of $\phi$. 
\end{remark}

Research on the porous medium equation has a long history and is still a very active field. We mention only a few works from the vast literature to give a taste.
When $f\equiv 0$, \eqref{eq:pme} reduces to the classical porous medium equation, and we refer to \cite{BenilanCrandallPierre1984,CaffarelliFriedman1979,ChasseigneVazquez2002,dePabloVazquez1991,V} for well-posedness and related properties. For the porous medium equation with a bistable reaction on a bounded interval, Aronson, Crandall and Peletier \cite{AronsonCrandallPeletier1982} showed that the long-time limits of solutions are steady states. If the spatial domain is $\R$, G\'arriz \cite{Garriz2020} showed that spreading solutions approach a travelling wave near each front. For the porous medium equation with a Fisher--KPP reaction term in dimensions $N\ge2$, Du, Quir\'os and Zhou \cite{DuQuirosZhou2020} obtained a logarithmic correction to the front position for radial solutions. Du, G\'arriz and Quir\'os \cite{DuGarrizQuiros2025} extended the results in \cite{DuQuirosZhou2020} to doubly nonlinear equations of the form $u_t=\Delta_p(u^m)+f(u)$. We refer to the monograph V\'azquez \cite{V} for an overview of the subject.
\medskip

We end this section by briefly describing the structure of the remaining part of the paper, and the ideas in the proofs of our main results. 

In Section 2, we
prove Theorem~\ref{thm:sharp}. While the approach in both Du-Matano \cite{DuMatano2010} and Lou-Zhou \cite{LZ} is based on the zero number result of Angenent \cite{A} and its generalizations, our proof here uses a very different approach. Suppose by way of contradiction that two ordered solutions are both transition solutions. By the strong comparison principle, the large solution is strictly greater than the small one wherever the latter is positive. After a suitable spatial translation,  on $(-L,L)$ both solutions converge to the same Type~II ground state $U$. We linearize the equation \eqref{eq:pme} about $U$ and use estimates of $\lvert(U^m)'\rvert$ to show that the linearized operator has a positive principal eigenvalue on a sub-interval of $(-L, L)$. Using the corresponding eigenfunction, we construct a time-increasing lower solution that lies between the two transition solutions, which allows us to show, by the comparison principle and estimates of this lower solution, that the two transition solutions are separated by a fixed positive amount for all large times, contradicting to the assumption that they both converge to $U$ on that interval.

The proof of Theorem~\ref{prop:counterexample} (the counter-example)  is given in Section 3. By the construction of $\phi_\sigma$, the initial function is always supported on two disjoint intervals. For every $\sigma\ge1$, the solution equals the stationary ground state $U$ on the first interval and tends to zero on the second. Thus transition occurs for every $\sigma\ge1$, while the positivity set stays fixed for all time.

Section 4 is devoted to the proof of Theorem~\ref{thm:finiteness}.   When $\phi_\infty\notin L^1(\R)$, we construct a lower solution and use it to find $T>0$ and $\mu>1$ such that $u^\sigma(T,\cdot)\ge\mu U$ on $\R$ for all large $\sigma$, where  $U$ is the Type~II ground state solving \eqref{eq:pulse}. By Theorem~\ref{thm:sharp} and the comparison principle, $u^\sigma$ spreads for all such $\sigma$. When $\phi_\infty\in L^1(\R)$, we first show that $u^\sigma$ converges locally uniformly to $u^\infty$ as $\sigma\to\infty$, where $u^\infty$ solves \eqref{eq:pme} with initial function $\phi_\infty$. If $\sigma_c<+\infty$, we compare $u^\infty$ with a spreading solution and obtain $u^\infty(T,b+2L)>0$ for some $T>0$. Conversely, if $u^\infty(T,b+2L)>0$, then $u^\sigma(T,b+2L)>0$ for all sufficiently large $\sigma$, which leads to, by a perturbation technique and the zero number argument of \cite{LZ},   $u^\sigma(t,x)\ge U(x-b-L)$ for all $t\ge T$ and $x\in\R$, which implies $\sigma_c<+\infty$ by Theorem \ref{thm:sharp}.

\section{Sharp transition}

We prove Theorem \ref{thm:sharp} in this section, which relies on the following two lemmas. We always assume that $f$ is a $C^2$ bistable nonlinearity.

\begin{lemma}\label{lem:strict-comparison}
Suppose $\{\phi_\sigma\}_{\sigma>0}$ satisfy \eqref{eq:Phi1}--\eqref{eq:Phi4}, and $u^\sigma$ is the solution of \eqref{eq:pme} with $u_0=\phi_\sigma$. Then for $0<\sigma_1<\sigma_2$ we have
\begin{equation}\label{eq:strict}
        u^{\sigma_2}(t,x)>u^{\sigma_1}(t,x)
        \quad\text{for all }t>0
        \text{ and }x\in\{u^{\sigma_1}(t,\cdot)>0\}.
\end{equation}
\end{lemma}

\begin{proof}  Denote $u_i=u^{\sigma_i}$ for $i=1,2$. 
By the comparison principle, we have $u_1\le u_2$. Set $w:=u_2-u_1\ge0$. Subtracting the equations for $u_1$ and $u_2$ and using the fundamental theorem of calculus, we obtain, wherever $u_1>0$,
\[
\begin{aligned}
w_t
&=(u_2^m-u_1^m)_{xx}+f(u_2)-f(u_1)\\
&=\left[mw\int_0^1\bigl(u_1+r (u_2-u_1)\bigr)^{m-1}\,\mathrm{d}r\right]_{xx}
+w\int_0^1 f'\bigl(u_1+r (u_2-u_1)\bigr)\,\mathrm{d}r\\
&=m\left[\int_0^1\bigl(u_1+ r (u_2-u_1)\bigr)^{m-1}\,\mathrm{d}r\right] w_{xx}+2m\left[\int_0^1\bigl(u_1+r (u_2-u_1)\bigr)^{m-1}\,\mathrm{d}r\right]_x w_x\\
&\quad+\left\{
m\left[\int_0^1\bigl(u_1+r (u_2-u_1)\bigr)^{m-1}\,\mathrm{d}r\right]_{xx}
+\int_0^1 f'\bigl(u_1+r (u_2-u_1)\bigr)\,\mathrm{d}r
\right\} w.
\end{aligned}
\]
In the right hand side of the last identity above, the coefficient of $w_{xx}$ is bounded from below by $m u_1^{m-1}$. Thus, on every compact subset of $\{(t,x):t>0,\ u_1(t,x)>0\}$, $w$ formally satisfies a uniformly parabolic equation with bounded coefficients.

Suppose, for the sake of contradiction, that there exist $t_0 > 0$ and $x_0$ such that $w(t_0, x_0) = 0$ and $u_1(t_0, x_0) > 0$. Let $D$ be the connected component of $\{x:u_1(t_0,x)>0\}$ containing $x_0$. By \cite[Section~3.2 and Proposition~A.2]{LZ}, $D$ contains a connected component $D_0$ of $\{\phi_{\sigma_1}>0\}$, and $u_1(t,x)>0$ for $x\in D_0$ and $t\geq 0$. By \eqref{eq:Phi4}, there exists $y_0\in D_0$ such that $\phi_{\sigma_2}(y_0)>\phi_{\sigma_1}(y_0)$, namely 
\[
w(0, y_0)>0.
\]

Since $x_0,y_0\in D$ and $D$ is an interval, we can choose an open interval $J$ containing $x_0$ and $y_0$ with $\overline J\subset D$. We have $\min_{x\in\overline J}u_1(t_0,x)>0$. By continuity, we can choose $h\in(0,t_0)$ such that
\[
\min_{(t,x)\in[t_0-h,t_0]\times\overline J}u_1(t,x)>0.
\]
Since $w\ge0$ and $w(t_0,x_0)=0$, the strong maximum principle applied to the equation of $w$ over $[t_0-h,t_0]\times J$ implies $w(t,x)\equiv 0$ in this set. In particular,  
\[
w(t_0,y_0)=0.
\]

As $u_1(t,x)>0$ for $x\in D_0$ and $t\geq 0$, we can apply
 the strong maximum principle to the equation of $w$ on $[0, t_0]\times D_0$ and use $w\geq 0$,  $w(t_0,y_0)=0$ to obtain $w\equiv 0$ in this set. This leads to
 \(
0=w(0,y_0)=\phi_{\sigma_2}(y_0)-\phi_{\sigma_1}(y_0)>0,
\)
a contradiction.
\end{proof}

Let $U$ be the symmetric Type~II ground state solution of~\cite[Section~6.1]{LZ} uniquely determined by 
\eqref{eq:pulse}.
By~\cite[Lemma~6.1 and Remark~6.2]{LZ}, with $d(x)=\operatorname{dist}(x,\partial(-L,L))=L-|x|$ for $x\in(-L,L)$,
\begin{equation}\label{eq:pulse-boundary}
U\sim C d^{2/(m-1)}\quad\text{as }d\to0.
\end{equation}
Linearizing \eqref{eq:pme} about $U$ on $(-L,L)$, we obtain the operator
\begin{equation}\label{eq:linearized}
\mathcal L_U\varphi:=(mU^{m-1}\varphi)''+f'(U)\varphi.
\end{equation}

The following  lemma plays a crucial role in our proof of Theorem \ref{thm:sharp}.

\begin{lemma}\label{lem:principal-eigenvalue}
There exists $\delta>0$ small such that, on $I:=(-L+\frac\delta 2,L-\frac\delta2)$, the following eigenvalue problem 
\begin{equation}\label{eq:dirichlet}
\begin{cases}
\mathcal L_U\varphi=\lambda\varphi, & x\in I,\\
\varphi=0, & x\in\partial I
\end{cases}
\end{equation}
has a positive principal eigenvalue $\lambda=\lambda_p$ $($whose corresponding eigenfunction $\varphi_p$ is well known to be of one sign in $I)$.
\end{lemma}

\begin{proof}
Setting $\psi:=mU^{m-1}\varphi$, we may rewrite $\mathcal L_U\varphi=\lambda\varphi$ as
\begin{equation}\label{eq:weighted-eigenvalue}
\psi''+\frac{f'(U)}{mU^{m-1}}\psi
=\frac{\lambda}{mU^{m-1}}\psi.
\end{equation}

Differentiating \eqref{eq:pulse}, we see that $(U^m)'$ solves \eqref{eq:weighted-eigenvalue} with $\lambda=0$ on $(-L,L)$. Set $v:=|(U^m)'|$. Then
\begin{equation}\label{eq:v-ode}
v''+\frac{f'(U)}{mU^{m-1}}v=0
\quad\text{in }(-L,0)\cup(0,L),\quad
v(0)=0,\quad v'(0^{\pm})=\pm f(\theta_1).
\end{equation}
Multiplying \eqref{eq:v-ode} by $\zeta\in C_c^\infty(-L,L)$ and integrating by parts on $(-L,0)$ and $(0,L)$, we obtain
\begin{equation}\label{eq:zero}
\int_{-L}^L\left(\frac{f'(U)}{mU^{m-1}}v\zeta-v'\zeta'\right)\,\mathrm{d}x
=2f(\theta_1)\zeta(0).
\end{equation}
On $(0,L)$, we have $v=-(U^m)'$. Using $|f(U)|\le C_0U$ and \eqref{eq:pulse-boundary}, we obtain
\[
\begin{aligned}
&|v'(x)|=|f(U(x))|\le C_0U(x)\le \tilde C(L-x)^{2/(m-1)},\\
&v(x)=\left|\int_x^L f(U(s))\,\mathrm{d}s\right|
\le \tilde C\int_x^L(L-s)^{2/(m-1)}\,\mathrm{d}s
\le \hat C(L-x)^{(m+1)/(m-1)}.
\end{aligned}
\]
Here $\tilde C$ and $\hat C$ denote positive constants independent of $x$. In what follows, for simplicity, we will use a generic $C$ for such constants, whose value may change from place to place.

 Since $U$ is even, $v$ and $|v'|$ are even, so the same estimates hold near $-L$. Using \eqref{eq:pulse-boundary} and the boundedness of \(f'\) on \([0,\theta_1]\), we obtain
\[
\left|\frac{f'(U)}{mU^{m-1}}\right|
\le \frac{\max\limits_{0\le s\le\theta_1}|f'(s)|}{mU^{m-1}}
\le Cd^{-2} \mbox{ in } (-L, L).
\]
Thus
\begin{equation}\label{eq:v-bounds}
v\le Cd^{(m+1)/(m-1)},\quad |v'|\le Cd^{2/(m-1)},\quad
\left|\frac{f'(U)}{mU^{m-1}}\right|\le Cd^{-2} \ \ \mbox{ in } (-L, L).
\end{equation}
Multiplying \eqref{eq:v-ode} by $v$ and integrating by parts on $(-L,0)$ and $(0,L)$, with the boundary terms vanishing since $v(0)=v(\pm L)=0$, we obtain
\begin{equation}\label{eq:v-energy}
\int_{-L}^L\left[\frac{f'(U)}{mU^{m-1}}v^2-(v')^2\right]\,\mathrm{d}x=0.
\end{equation}
Choose $0\le\chi\in C_c^\infty(-L,L)$ with $\chi(0)>0$. Taking $\zeta=\chi$ in \eqref{eq:zero} and using \eqref{eq:v-energy}, we obtain, for $0<\varepsilon\ll1$,
{\small \begin{equation}\label{eq:rayleigh-test}
\int_{-L}^L\left[
\frac{f'(U)}{mU^{m-1}}(v+\varepsilon\chi)^2
-(v'+\varepsilon\chi')^2\right]\,\mathrm{d}x
=\varepsilon \left\{4f(\theta_1)\chi(0)
+\varepsilon\int_{-L}^L
\left[\frac{f'(U)}{mU^{m-1}}\chi^2-(\chi')^2\right]\,\mathrm{d}x\right\}>0.
\end{equation}}

Fix such a small $\varepsilon$ and for small $\delta>0$, take a smooth cutoff function $\rho_\delta$ satisfying
\[
\mbox{ $0\le\rho_\delta\le1$ with $\rho_\delta=0$ for $d(x)\le\delta$, $\rho_\delta=1$ for $d(x)\ge2\delta$, and $|\rho_\delta'|\le C/\delta$.}
\]
 Define $I:=(-L+\frac\delta 2,L-\frac\delta2)$; then clearly $\rho_\delta(v+\varepsilon\chi)\in H_0^1(I)$. Since $\rho_\delta=1$ on $\{d\ge2\delta\}$ and $\chi=0$ on $\{d<2\delta\}$, we obtain from \eqref{eq:v-bounds} and \eqref{eq:rayleigh-test}, for sufficiently small $\delta$,
{\small \[
\begin{aligned}
&\quad\int_I\, \left\{
\frac{f'(U)}{mU^{m-1}}\rho_\delta^2(v+\varepsilon\chi)^2
-\big[(\rho_\delta(v+\varepsilon\chi))'\big]^2 
\right\}\,\mathrm{d}x \\
&=\int_{-L}^{L}\left[
\frac{f'(U)}{mU^{m-1}}(v+\varepsilon\chi)^2
-(v'+\varepsilon\chi')^2
\right]\,\mathrm{d}x+\int_{\{d<2\delta\}}\left[
\frac{f'(U)}{mU^{m-1}}(\rho_\delta^2-1)v^2
-[(\rho_\delta v)']^2+(v')^2
\right]\,\mathrm{d}x\\
&\ge\int_{-L}^{L}\left[
\frac{f'(U)}{mU^{m-1}}(v+\varepsilon\chi)^2
-(v'+\varepsilon\chi')^2
\right]\,\mathrm{d}x-C\int_{\{d<2\delta\}}d^\frac 4{m-1}dx\\
&=
\int_{-L}^{L}\left[
\frac{f'(U)}{mU^{m-1}}(v+\varepsilon\chi)^2
-(v'+\varepsilon\chi')^2
\right]\,\mathrm{d}x-C\int_0^{2\delta}z^\frac 4{m-1}dz
\\
& =\int_{-L}^{L}\left[
\frac{f'(U)}{mU^{m-1}}(v+\varepsilon\chi)^2
-(v'+\varepsilon\chi')^2
\right]\,\mathrm{d}x-C\delta^{(m+3)/(m-1)}>0.
\end{aligned}
\]}
This implies, by the Rayleigh quotient expression of the principal eigenvalue of \eqref{eq:weighted-eigenvalue}, 
\[
\lambda_p=\sup_{0\ne\zeta\in H_0^1(I)}
\frac{\displaystyle\int_I
\left(\frac{f'(U)}{mU^{m-1}}\zeta^2-(\zeta')^2\right)\,\mathrm{d}x}
{\displaystyle\int_I\frac{\zeta^2}{mU^{m-1}}\,\mathrm{d}x}>0.
\]
Let $\psi_p>0$ in $I$ be the corresponding eigenfunction with $\psi_p=0$ on $\partial I$, and $\varphi_p:=\psi_p/(mU^{m-1})$. It is now clear from  \eqref{eq:linearized} and \eqref{eq:weighted-eigenvalue} that \eqref{eq:dirichlet} has a positive principal eigenvalue $\lambda_p$ with corresponding eigenfunction $\varphi_p$.
\end{proof}

\begin{proof}[Proof of Theorem~\ref{thm:sharp}] \mbox{}
\smallskip

By Proposition \ref{prop:trichotomy}, it suffices to
 rule out transition at two distinct parameter values. Suppose, for the sake of contradiction, that there exist $0<\sigma_1<\sigma_2$ such that
\(
u_i:=u^{\sigma_i}\to Q_i\not\equiv0
\text{ in }L^\infty(\mathbb R),~ i=1,2.
\)

By the comparison principle, we have $u_1\le u_2$. Passing to the limit as $t\to\infty$, we obtain $Q_1\le Q_2$. 
By Proposition~\ref{prop:trichotomy}, each $Q_i$ is a finite sum of translates of $U$ with disjoint positivity intervals. At a maximum point $z$ of $Q_1$, we have $\theta_1=Q_1(z)\le Q_2(z)\le\theta_1$. Thus $Q_1=Q_2=U(\cdot-z)$ on $(z-L,z+L)$. 

Let $I$, $\lambda_p$ and $\varphi_p$ be given in Lemma~\ref{lem:principal-eigenvalue}.
By a simple translation of the variable $x$ we may assume $z=0$, and so, as $t\to\infty$,
\begin{equation}\label{eq:convergence}
u_i(t,\cdot)\to U\quad\text{in }C^2(\overline I) \mbox{ for } i=1,2,
\end{equation}
where we have used \cite[(1.6)]{LZ} for the $C^2$ convergence.

Choose a nonnegative $\chi_0\in C^\infty(\overline I)$ with $\chi_0\bigl(\pm(L-\delta/2)\bigr)=\chi_0'\bigl(\pm(L-\delta/2)\bigr)=0$ and $\chi_0''\bigl(\pm(L-\delta/2)\bigr)>0$. 
Then set
\begin{equation}\label{eq:lower-solution}
\underline u(t,x):=u_1(t,x)+\varepsilon e^{\lambda_p(t-T)/2}
\bigl(\varphi_p(x)+\kappa\chi_0(x)\bigr),
\quad t\ge T,\quad x\in\overline I.
\end{equation}
We verify that $\underline u$ is a lower solution when compared with $u_2$ for $t\in [T, T+T_0]$ and $x\in I$ if $\kappa>0$ is small,  $T$ is large, and  $\varepsilon_0:=\varepsilon e^{\lambda_p T_0/2}$ is small.

At $x=\pm(L-\delta/2)$, we have $(\mathcal L_U-\lambda_p/2)\chi_0=mU^{m-1}\chi_0''>0$. By continuity, we have the same inequality on $L-\delta/2-r\le |x|\le L-\delta/2$ for some small $r>0$. Since $\varphi_p$ has a positive minimum on $|x|\le L-\delta/2-r$, we obtain from \eqref{eq:dirichlet}, for sufficiently small $\kappa>0$ and some $\xi_0>0$,
\begin{equation}\label{eq:margin}
\begin{aligned}
\left(\mathcal L_U-\frac{\lambda_p}{2}\right)(\varphi_p+\kappa\chi_0)
=\frac{\lambda_p}{2}\varphi_p
+\kappa\left(\mathcal L_U-\frac{\lambda_p}{2}\right)\chi_0\geq \xi_0>0\quad\text{on }\overline I.
\end{aligned}
\end{equation}

Fix such a $\kappa$.  By \eqref{eq:convergence}, we see that $u_1$ and $u_2$ are bounded away from zero on $[T,\infty)\times\overline I$ when $T$ is large enough. We may now apply  Taylor's formula and \eqref{eq:lower-solution}, \eqref{eq:margin} to obtain, for $t\in [T, T+T_0]$ and $x\in I$,
\[
\begin{aligned}
\underline u_t-(\underline u^m)_{xx}-f(\underline u)
&=(\underline u-u_1)_t-(\underline u^m-u_1^m)_{xx}
-\bigl(f(\underline u)-f(u_1)\bigr)\\
&=-\varepsilon e^{\lambda_p(t-T)/2}
\left(\mathcal L_U-\frac{\lambda_p}{2}\right)
(\varphi_p+\kappa\chi_0)\\
&\quad-\left[\underline u^m-u_1^m
-mu_1^{m-1}(\underline u-u_1)\right]_{xx}\\
&\quad-\left[f(\underline u)-f(u_1)
-f'(u_1)(\underline u-u_1)\right]\\
&\quad-\left[m(u_1^{m-1}-U^{m-1})(\underline u-u_1)\right]_{xx}
-\bigl(f'(u_1)-f'(U)\bigr)(\underline u-u_1)\\
&=-\varepsilon e^{\lambda_p(t-T)/2}
\left(\mathcal L_U-\frac{\lambda_p}{2}\right)
(\varphi_p+\kappa\chi_0)\\
&\quad-\big[
m(m-1)(\underline u-u_1)^2
\int_0^1(1-s)\bigl(u_1+s(\underline u-u_1)\bigr)^{m-2}\,\mathrm{d}s
\big]_{xx}\\
&\quad-(\underline u-u_1)^2
\int_0^1(1-s)f''\bigl(u_1+s(\underline u-u_1)\bigr)\,\mathrm{d}s\\
&\quad-\big[
m(m-1)(u_1-U)(\underline u-u_1)
\int_0^1\bigl(U+s(u_1-U)\bigr)^{m-2}\,\mathrm{d}s
\big]_{xx}\\
&\quad-(u_1-U)(\underline u-u_1)
\int_0^1f''\bigl(U+s(u_1-U)\bigr)\,\mathrm{d}s\\
&\le-\varepsilon e^{\lambda_p(t-T)/2}\xi_0
 +C\varepsilon^2e^{\lambda_p(t-T)}
+C\varepsilon e^{\lambda_p(t-T)/2}
\|u_1(t,\cdot)-U\|_{C^2(\overline I)}\\
&
\leq\varepsilon e^{\lambda_p(t-T)/2}\left[- \xi_0 +C\varepsilon e^{\lambda_pT_0/2}+C 
\|u_1(t,\cdot)-U\|_{C^2(\overline I)}\right]\\
&\leq 0,
\end{aligned}
\]
provided that $T>0$ is sufficiently large and $\varepsilon_0=\varepsilon e^{\lambda_pT_0/2}>0$ is sufficiently small so that
\[
C\varepsilon_0 \leq \xi_0/2 \mbox{ and } C\|u_1(t,\cdot)-U\|_{C^2(\overline I)}\leq\xi_0/2  \mbox{ for } t\geq T,
\]
which is possible due to \eqref{eq:convergence}. We thus obtain, for such fixed $\varepsilon_0$ and $T$,
\begin{equation} \label{eq:negative}
\underline u_t\leq (\underline u^m)_{xx}+ f(\underline u) \mbox{ for } t\in [T, T+T_0],\ x\in I.
\end{equation}

By Lemma~\ref{lem:strict-comparison} and \eqref{eq:lower-solution}, there exists $\varepsilon_T>0$ small  such that
for every $\varepsilon\in (0,\varepsilon_T]$,
\[
\underline u(T,\cdot)=u_1(T,\cdot)+\varepsilon(\varphi_p+\kappa\chi_0)
 \le u_2(T,\cdot) \mbox{ on $\overline I$.}
 \]
  For $x\in\partial I=\{\pm(L-\delta/2)\}$, we have $\underline u(t,x)=u_1(t,x)\le u_2(t,x)$ for all $t>0$. In view of \eqref{eq:negative} and $\underline u\ge u_1>0$ on $[T,\infty)\times I$, the parabolic comparison principle can be applied to compare $\underline u$ with $u_2$ over $[T, T+T_0]\times I$ to infer $\underline u\le u_2$ in this region.  It follows that,  at $t=t_*:=T+T_0$,
\begin{equation}\label{contr}
\|u_2(t_*,\cdot)-u_1(t_*,\cdot)\|_{L^\infty(I)}
\ge \|\underline u(t_*,\cdot)-u_1(t_*,\cdot)\|_{L^\infty(I)}=
\varepsilon_0\|\varphi_p+\kappa\chi_0\|_{L^\infty(I)}>0.
\end{equation}
From $\varepsilon_0=\varepsilon e^{\lambda_pT_0/2}$ we see that $T_0=T_0(\varepsilon)\to \infty$ as
$\varepsilon\to 0$, and  hence $t_*=t_*(\varepsilon)\to\infty$ as $\varepsilon\to 0$.  On the other hand, by  \eqref{eq:convergence}, the first term in \eqref{contr} tends to zero
as $\varepsilon\to 0$; this  contradiction completes the proof.
\end{proof}

\section{A counterexample}

We prove Theorem \ref{prop:counterexample} in this section.
Set
\[
\overline u(t,x)=U(x)+\varepsilon e^{-\gamma t}U(x-c).
\]
Since $U(x)U(x-c)=0$ and $f(0)=0$, we have
\[
\overline u^m(x)=U^m(x)+(\varepsilon e^{-\gamma t})^m U^m(x-c),\quad
f(\overline u(x))=f(U(x))+f(\varepsilon e^{-\gamma t}U(x-c)).
\]
By \eqref{consts} and the choice of $\varepsilon$ we further have
\[
f(\varepsilon e^{-\gamma t}U(x-c))\leq -2\gamma \varepsilon e^{-\gamma t}U(x-c).
\]
Therefore
\[
f(\overline u(x))\leq f(U(x))-2\gamma \varepsilon e^{-\gamma t}U(x-c).
\]

We now calculate, using  $f(U)\geq -C_0U$ and \eqref{consts},
\[
\begin{aligned}
\overline u_t-(\overline u^m)_{xx}&=- \gamma \varepsilon e^{-\gamma t}U(\cdot-c)+f(U)+\Big(\varepsilon e^{-\gamma t}\Big)^m f(U(\cdot-c))\\
&\geq f(U)-\big[C_0\Big(\varepsilon e^{-\gamma t}\Big)^{m-1}+\gamma\big]\varepsilon e^{-\gamma t}U(\cdot-c)\\
&\geq f(U)-2\gamma \varepsilon e^{-\gamma t}U(\cdot-c)\\
&\geq f(\overline u).
\end{aligned}
\]
Thus $\overline u$ is an upper solution of \eqref{eq:pme}.

By \eqref{eq:counterexample-family}, we have $0\le u^\sigma(0,\cdot)=\phi_\sigma\le\overline u(0,\cdot)$ for every $\sigma>0$. Thus we can use  the comparison principle to conclude that
\begin{equation}\label{eq:counterexample-upper}
0\le u^\sigma(t,x)\le \overline u(t,x)=U(x)+\varepsilon e^{-\gamma t}U(x-c)
\quad\mbox{for }  t\ge0,\quad x\in\R.
\end{equation}
Combining \eqref{eq:counterexample-upper} with \cite[Proposition~A.2]{LZ}, we obtain
\[
\{u^\sigma(t,\cdot)>0\}=\{\phi_\sigma>0\}
=(-L,L)\cup(c-L,c+L)\quad\mbox{for }  t\ge0.
\]

If $\sigma\ge1$, then $u^\sigma(0,\cdot)=\phi_\sigma\ge U$, and since $U$ is a stationary solution of \eqref{eq:pme}, by the comparison principle and \eqref{eq:counterexample-upper}, we obtain
\[
0\le u^\sigma(t,x)-U(x)\le\overline u(t,x)-U(x)=\varepsilon e^{-\gamma t}U(x-c)
\quad\mbox{for }  t\ge0,\quad x\in\R.
\]
Thus $u^\sigma(t,\cdot)\to U$ uniformly in $\R$ as $t\to\infty$ for every $\sigma\ge1$. This completes the proof of Theorem \ref{prop:counterexample}.
\qed

\section{Criteria for the critical value $\sigma_c$ to be finite}

We prove Theorem \ref{thm:finiteness} in this section, and so assume all the conditions in this theorem are satisfied.
Let $U$ be given by \eqref{eq:pulse}. By \eqref{eq:bistable} and \eqref{eq:absorption-growth}, there exists $K>0$ such that
\begin{equation}\label{eq:reaction-bound}
-K(u+u^m)\le f(u)\le Ku\quad \mbox{ for } u\ge0.
\end{equation}

\begin{lemma}\label{lem:infinite-mass} If
 $\phi_\infty:=\lim_{\sigma\to\infty}\phi_\sigma\notin L^1(\R)$, then there exists $T>0$ such that $\min_{|x|\le L}u^\sigma(T,x)>\theta_1$ for all sufficiently large $\sigma$, where $L$ and $\theta_1$ are given by \eqref{eq:pulse}.
\end{lemma}

\begin{proof}
By \eqref{eq:Phi2} and the monotone convergence theorem, we have $\|\phi_\sigma\|_1\to\infty$ as $\sigma\to\infty$. Let $w^\sigma$ solve
\begin{equation}\label{eq:absorption}
\begin{cases}
w^\sigma_t=[(w^\sigma)^m]_{xx}-K(w^\sigma)^m,
& t>0,\quad x\in\R,\\
w^\sigma(0,x)=\phi_\sigma(x),
& x\in\R.
\end{cases}
\end{equation}
We first obtain a lower bound for $w^\sigma$ on $[-L,L]$ at fixed positive times. Set
\[
z^\sigma(s,x)=\frac{w^\sigma(\|\phi_\sigma\|_1^{1-m}s,x)}{\|\phi_\sigma\|_1}.
\]
By \eqref{eq:absorption}, we obtain
\begin{equation}\label{eq:normalized}
\begin{cases}
z^\sigma_s=[(z^\sigma)^m]_{xx}-K(z^\sigma)^m,
& s>0,\quad x\in\R,\\
z^\sigma(0,x)=\phi_\sigma(x)/\|\phi_\sigma\|_1,
& x\in\R.
\end{cases}
\end{equation}
Since $\|z^\sigma(0,\cdot)\|_1=1$, we can use the comparison principle, mass conservation \cite[Section~9.5]{V}, and the estimate for the porous medium equation \cite[Section~17.5]{V} to obtain
\[
\|z^\sigma(s,\cdot)\|_1\le1,\quad
\|z^\sigma(s,\cdot)\|_\infty\le Cs^{-1/(m+1)},\quad s>0.
\]

Choose $0\le\chi\le1$ in $C_c^\infty(\R)$ with $\chi=1$ on $[-b,b]$. Testing the equation for $z^\sigma$ with $\chi$ and integrating by parts, we obtain
\[
\begin{aligned}
\int_{\R}z^\sigma(s,x)\chi(x)\,\mathrm{d}x
&=1+\int_0^s\int_{\R}[z^\sigma(t,x)]^m
   \bigl[\chi''(x)-K\chi(x)\bigr]\,\mathrm{d}x\,\mathrm{d}t\\
&\ge1-C\int_0^s
\|z^\sigma(t,\cdot)\|_\infty^{m-1}\|z^\sigma(t,\cdot)\|_1
\,\mathrm{d}t\\
&\ge1-C\int_0^st^{-(m-1)/(m+1)}\,\mathrm{d}t
\ge1-Cs^{2/(m+1)}.
\end{aligned}
\]
Fix $s_0>0$  small such that $Cs_0^{2/(m+1)}\le1/2$, and choose $x_\sigma\in\operatorname{supp}\chi$ such that
\[
z^\sigma(s_0,x_\sigma)=\max_{x\in\operatorname{supp}\chi}z^\sigma(s_0,x).
\]
Then
\[
\frac12\le\int_{\R}z^\sigma(s_0,x)\chi(x)\,\mathrm{d}x
\le z^\sigma(s_0,x_\sigma)\int_{\R}\chi(x)\,\mathrm{d}x,
\]
and so \[z^\sigma(s_0,x_\sigma)\ge\left(2\int_{\R}\chi(x)\,\mathrm{d}x\right)^{-1}>0.\]

Since $z^\sigma$ is uniformly bounded for $s\ge s_0/2$, the term $-K(z^\sigma)^m$ in the equation
\[
z^\sigma_s-[(z^\sigma)^m]_{xx}=-K(z^\sigma)^m
\]
 is also uniformly bounded for $s\ge s_0/2$, $x\in\R$, and such a bound is independent of $\sigma>0$. Applying the local continuity estimate \cite[Theorem~7.1]{V} to the above equation, we find that $z^\sigma(s_0,\cdot)$ is equicontinuous on a fixed compact interval of $x$ containing $\operatorname{supp}\chi$ in its interior, with the modulus of continuity independent of $\sigma$. Hence there exists $r>0$, independent of $\sigma$, such that
\[
z^\sigma(s_0,x)\ge\frac12 z^\sigma(s_0,x_\sigma)
\ge\left(4\int_{\R}\chi(x)\,\mathrm{d}x\right)^{-1}
\quad\text{for } |x-x_\sigma|\le r.
\]
This allows us to choose a function $0\not\equiv\psi\in C_c(\R)$ such that
\[
0\le\psi\le [K(m-1)]^{-1/(m-1)},\quad
z^\sigma(s_0,x)\ge\psi(x-x_\sigma) \mbox{ for } x\in\R.
\]

Let $q$ solve
\begin{equation}\label{eq:rescaled}
\begin{cases}
q_s=(q^m)_{xx}+\dfrac{q}{m-1}-Kq^m,
& s>0,\quad x\in\R,\\
q(0,x)=\psi(x), & x\in\R.
\end{cases}
\end{equation}
By the comparison principle, we have $0\le q\le[K(m-1)]^{-1/(m-1)}$. Let $v$ solve
\[
\begin{cases}
v_s=(v^m)_{xx}+\dfrac{\min\{1,m-1\}}{m-1}v
\bigl(1-[K(m-1)]^{1/(m-1)}v\bigr),
& s>0,\quad x\in\R,\\
v(0,x)=\psi(x), & x\in\R.
\end{cases}
\]
By the comparison principle, $0\le v\le[K(m-1)]^{-1/(m-1)}$. 
For $m\ge2$ we easily see that this inequality leads to
\[
\frac{\min\{1,m-1\}}{m-1}v
\bigl(1-[K(m-1)]^{1/(m-1)}v\bigr)\\
\le\frac{v}{m-1}\bigl[1-K(m-1)v^{m-1}\bigr]=\frac{v}{m-1}-Kv^m.
\]
For $1<m< 2$, we have
\[
\frac{\min\{1,m-1\}}{m-1}v
\bigl(1-[K(m-1)]^{1/(m-1)}v\bigr])=v\bigl(1-[K(m-1)]^{1/(m-1)}v\bigr),
\]
and the inequality
\[
v\bigl(1-[K(m-1)]^{1/(m-1)}v\bigr)\leq \frac{v}{m-1}-Kv^m
\]
is equivalent to
\[
1 -[K(m-1)]^{1/(m-1)}v\leq \frac 1{m-1}-K v^{m-1} \iff  K v^{m-1}\leq \frac{2-m}{m-1}+[K(m-1)]^{1/(m-1)}v.
\]
By elementary calculus, with $1<m< 2$, the last inequality holds for all $v\geq 0$, with equality holding at $v=[K(m-1)]^{-1/(m-1)}$.

Thus using the equation for $v$  we always have
\[
\begin{aligned}
v_s-(v^m)_{xx}
&=\frac{\min\{1,m-1\}}{m-1}v
\bigl[1-[K(m-1)]^{1/(m-1)}v\bigr]\\
&\le
\frac{v}{m-1}-Kv^m.
\end{aligned}
\]
Since $v(0,\cdot)=q(0,\cdot)=\psi$, we can apply the comparison principle to obtain
\begin{equation}\label{eq:logistic-comparison}
v(s,x)\le q(s,x)\le[K(m-1)]^{-1/(m-1)}
\quad\text{for }s\ge0,\quad x\in\R.
\end{equation}

To study the limit of $v(s,x)$ as $s\to\infty$, set
\[
\widetilde v(t,x):=[K(m-1)]^{1/(m-1)}v\bigl(K(m-1)t,x\bigr).
\]
Using the equation for $v$, we obtain
\[
\begin{cases}
\widetilde v_t=(\widetilde v^m)_{xx}
+K\min\{1,m-1\}\,\widetilde v(1-\widetilde v),
& t>0,\quad x\in\R,\\
\widetilde v(0,x)=[K(m-1)]^{1/(m-1)}\psi(x),
& x\in\R.
\end{cases}
\]
This is a standard KPP porous medium equation, and it is well known (see, for example,  \cite[Theorem~1.3]{LZ}) that $\widetilde v(t,\cdot)\to1$ locally uniformly as $t\to\infty$. Hence $v(s,\cdot)\to[K(m-1)]^{-1/(m-1)}$ locally uniformly as $s\to\infty$. Letting $s\to\infty$ in \eqref{eq:logistic-comparison}, we obtain
\begin{equation}\label{eq:auxiliary-limit}
q(s,\cdot)\to[K(m-1)]^{-1/(m-1)}
\quad\text{locally uniformly as }s\to\infty.
\end{equation}

Using \eqref{eq:rescaled}, by a direct calculation we see that  $(1+s)^{-1/(m-1)}q(\log(1+s),x)$ satisfies  the differential equation in \eqref{eq:normalized} with initial data $\psi$.
Since $z^\sigma(s_0,x)\ge\psi(x-x_\sigma)$, we can apply the comparison principle  to obtain
\[
z^\sigma(s,x)\ge(1+s-s_0)^{-1/(m-1)}
q(\log(1+s-s_0),x-x_\sigma)\quad \mbox{ for } s\ge s_0,\ x\in\R.
\]
Taking $s=\|\phi_\sigma\|_1^{m-1}t$, we obtain
\[
w^\sigma(t,x)\ge
\frac{\|\phi_\sigma\|_1}{(1+\|\phi_\sigma\|_1^{m-1}t-s_0)^{1/(m-1)}}
q\!\left(\log(1+\|\phi_\sigma\|_1^{m-1}t-s_0),x-x_\sigma\right).
\]
Fix $t>s_0/\|\phi_\sigma\|_1^{m-1}$. Since $x_\sigma\in\operatorname{supp}\chi$, the points $x-x_\sigma$ with $|x|\le L$ lie in a fixed compact interval. Thus by \eqref{eq:auxiliary-limit} and the fact that $\|\phi_\sigma\|_1\to\infty$ as $\sigma\to\infty$, we obtain
\begin{equation}\label{eq:absorption-limit}
\liminf_{\sigma\to\infty}\inf_{|x|\le L}w^\sigma(t,x)
\ge[K(m-1)t]^{-1/(m-1)}\quad \mbox{ for every }\  t>0.
\end{equation}

To compare with $u^\sigma$, set
\[
\underline u^\sigma(t,x):=e^{-Kt}w^\sigma\!\Big(\frac{1-e^{-K(m-1)t}}{K(m-1)},x\Big).
\]
We now show that $\underline u^\sigma$ is a  lower solution of \eqref{eq:pme} with initial data $\phi_\sigma$. Indeed, by direct calculation we have, using \eqref{eq:reaction-bound},
\[
\underline u^\sigma_t-[(\underline u^\sigma)^m]_{xx}=-K\underline u^\sigma - K(\underline u^\sigma)^m\leq f(\underline u^\sigma),
\]
Therefore we can use
 the comparison principle to conclude $u^\sigma\ge\underline u^\sigma$, and by \eqref{eq:absorption-limit}, 
\[
\liminf_{\sigma\to\infty}\inf_{|x|\le L}u^\sigma(t,x)
\ge e^{-Kt}(1-e^{-K(m-1)t})^{-1/(m-1)}
=(e^{K(m-1)t}-1)^{-1/(m-1)}.
\]
Choose $T>0$ so that $(e^{K(m-1)T}-1)^{-1/(m-1)}>\theta_1$. Then
\[
\min_{|x|\le L}u^\sigma(T,x)>\theta_1\quad
\text{for all sufficiently large }\sigma.
\]
The proof is now complete.
\end{proof}

\begin{lemma}\label{lem:finite-time-spreading}
 If $u^\sigma(T,b+2L)>0$ for some $T>0$, where $L$ is given by \eqref{eq:pulse}, then $u^\sigma$ spreads.
\end{lemma}

\begin{proof}
For $0<\varepsilon\le1$, let $v_\varepsilon$ solve \eqref{eq:pme} with initial data $\phi_\sigma+\varepsilon(b^2-x^2)_+$. By the comparison principle, we have $v_\varepsilon\geq u^\sigma$ and so $v_\varepsilon(T,b+2L)\ge u^\sigma(T,b+2L)>0$. We also have
\begin{equation}\label{t=0}
\{v_\varepsilon(0,\cdot)>0\}=(-b,b),\quad
\{x:U(x-b-L)>0\}=(b,b+2L).
\end{equation}
By \cite[Section~3.2 and Proposition~A.2]{LZ}, for every $t\geq 0$, $\{v_\varepsilon(t,\cdot)>0\}$ is an interval containing $(-b,b)$. Therefore $\{v_\varepsilon(T,\cdot)>0\}$ is an interval containing $(-b,b)$ and $b+2L$. In particular,
\[
v_\varepsilon(T,\cdot)>0\quad\text{on }[b,b+2L].
\]
By \cite[Lemma~3.5]{LZ}, \eqref{t=0} implies
\begin{equation}\label{eq:intersections}
\#\{x\in\R:v_\varepsilon(T,x)=U(x-b-L)>0\}\le1,
\end{equation}
which in turn implies $v_\varepsilon(T,x)\ge U(x-b-L)$ for all $x\in\R$. Indeed,
suppose for the sake of contradiction that there exists $x_0\in \R$ such that $0\leq v_\varepsilon(T,x_0)<U(x_0-b-L)$. Then necessarily $x_0\in (b,b+2L)=\{x:U(x-b-L)>0\}$.
Since $v_\varepsilon(T,b)>U(-L)=0$ and $v_\varepsilon(T,b+2L)>U(L)=0$, by continuity there exist $x_1\in(b,x_0)$ and $x_2\in(x_0,b+2L)$ such that
\[
v_\varepsilon(T,x_i)=U(x_i-b-L)>0,\quad i=1,2.
\]
This contradicts \eqref{eq:intersections}. Hence $v_\varepsilon(T,x)\ge U(x-b-L)$ for all $x\in\R$.

By the comparison principle, $u^\sigma\le v_\varepsilon\le v_1$ for $0<\varepsilon\le1$. Choose $\zeta\in C_c^\infty(\R)$ with $\zeta=1$ on an interval containing the support of $v_1(s,\cdot)$ for every $0\le s\le T$. Subtracting the two weak formulations of \eqref{eq:pme} for $v_\varepsilon$ and $u^\sigma$, respectively, with the same test function $\zeta(x)$ over $[0,t]\times\R$ (see (1.5) in \cite{LZ}), we obtain, for $0\le t\le T$,
\[
\begin{aligned}
\|v_\varepsilon(t,\cdot)-u^\sigma(t,\cdot)\|_1
&=\varepsilon\int_{-b}^b(b^2-x^2)\,\mathrm{d}x
+\int_0^t\int_{\R}\bigl[f(v_\varepsilon)-f(u^\sigma)\bigr]
\,\mathrm{d}x\,\mathrm{d}s\\
&\le\varepsilon\int_{-b}^b(b^2-x^2)\,\mathrm{d}x
+C\int_0^t\|v_\varepsilon(s,\cdot)-u^\sigma(s,\cdot)\|_1\,\mathrm{d}s.
\end{aligned}
\]
By Gr\"onwall's inequality and $v_\varepsilon(T,x)\ge U(x-b-L)$, we obtain
\[
\begin{aligned}
\|[U(\cdot-b-L)-u^\sigma(T,\cdot)]_+\|_1
&\le \|v_\varepsilon(T,\cdot)-u^\sigma(T,\cdot)\|_1\\
&\le e^{CT}\varepsilon\int_{-b}^b(b^2-x^2)\,\mathrm{d}x
\to0\quad\text{as }\varepsilon\downarrow0.
\end{aligned}
\]
This implies $\|[U(\cdot-b-L)-u^\sigma(T,\cdot)]_+\|_1=0$ and hence $u^\sigma(T,x)\ge U(x-b-L)$ on $\R$. Since $U(\cdot-b-L)$ is stationary, by the comparison principle we obtain
\[
u^\sigma(t,x)\ge U(x-b-L)\quad \mbox{ for } t\ge T,\ x\in\R,\quad \mbox{ and thus }
u^\sigma(t,b+L)\ge\theta_1\quad \mbox{ for } t\ge T.
\]
Suppose, for the sake of contradiction, that $u^\sigma$ does not spread. By Theorem \ref{thm:sharp}, $u^\sigma(t,\cdot)\to Q$ uniformly as $t\to\infty$, where either $Q=0$ or $Q=\sum_{j=1}^k U(\cdot-z_j)$. In the latter case, by \cite[Theorem~1.1]{LZ} we have $z_j\in[-b,b]$ for all $j$. Therefore $b+L-z_j\ge L$, and hence $U(b+L-z_j)=0$ by \eqref{eq:pulse}. Thus $Q(b+L)=0$ in both cases. On the other hand,
\[
Q(b+L)=\lim_{t\to\infty}u^\sigma(t,b+L)\ge\theta_1>0.
\]
This contradiction shows that $u^\sigma$ spreads.
\end{proof}

\begin{proof}[Proof of Theorem~\ref{thm:finiteness}]
\mbox{}

\smallskip

\textit{{\bf (i)} The case $\phi_\infty\notin L^1(\R)$.}
By Lemma~\ref{lem:infinite-mass}, there exist $\sigma,T>0$ such that $\min_{|x|\le L}u^\sigma(T,x)>\theta_1$.

Consider the family $\{\mu U\}_{\mu>0}$, which satisfies \eqref{eq:Phi1}--\eqref{eq:Phi4}. By uniqueness \cite[Proposition~A.1]{LZ}, the solution of \eqref{eq:pme} with initial data $U$ is $U$ for all $t\ge0$. Thus we have transition at $\mu=1$. By Theorem~\ref{thm:sharp}, the solution of \eqref{eq:pme} with initial data $\mu U$ spreads whenever $\mu>1$.

Choose $\mu>1$ such that $\mu\theta_1\le\min_{|x|\le L}u^\sigma(T,x)$. By \eqref{eq:pulse}, we then have $u^\sigma(T,\cdot)\ge\mu U$ on $\R$. Let $v$ be the solution of \eqref{eq:pme} with initial data $\mu U$ (and so it spreads). By the comparison principle, we have $u^\sigma(T+t,x)\ge v(t,x)$ for $t\ge0$ and $x\in\R$. By Theorem~\ref{thm:sharp}, we conclude that $u^\sigma$ spreads and $\sigma_c<\infty$.

\medskip

\textit{{\bf (ii)} The case $\phi_\infty\in L^1(\R)$.}
Let $\overline u$ solve
\[
\begin{cases}
\overline u_t=(\overline u^m)_{xx}+K\overline u,
& t>0,\quad x\in\R,\\
\overline u(0,x)=\phi_\infty(x), & x\in\R.
\end{cases}
\]
Since $K\overline u\geq f(\overline u)$ by \eqref{eq:reaction-bound}, 
and  $\phi_\sigma\le\phi_\infty$, by the comparison principle we have $u^\sigma\le\overline u$.

Let $s=(e^{K(m-1)t}-1)/[K(m-1)]$ and set $\widetilde u(s,x)=e^{-Kt}\overline u(t,x)$. Then
\[
\begin{cases}
\widetilde u_s=(\widetilde u^m)_{xx},
& s>0,\quad x\in\R,\\
\widetilde u(0,x)=\phi_\infty(x), & x\in\R.
\end{cases}
\]
Using mass conservation \cite[Section~9.5]{V} and the estimate for the porous medium equation \cite[Section~17.5]{V}, together with $s\ge t$ and $u^\sigma\le\overline u$, we obtain, for any $T>0$,
\begin{equation}\label{eq:finite-mass}
\|u^\sigma(t,\cdot)\|_\infty
\le C_Tt^{-1/(m+1)}\|\phi_\infty\|_1^{2/(m+1)},\quad
\|u^\sigma(t,\cdot)\|_1\le e^{Kt}\|\phi_\infty\|_1\quad\mbox{for } 0<t\leq T.
\end{equation}
By the comparison principle, $u^\sigma$ is nondecreasing in $\sigma$ and converges pointwise to $u^\infty$. Fix $0<\delta<T$ and $R>0$. By \eqref{eq:finite-mass}, $u^\sigma$ is uniformly bounded for $\delta/2\le t\le T+1$. Applying the local H\"older estimate \cite[(2.2)]{LZ}, we obtain a uniform H\"older bound for $u^\sigma$ on $[\delta,T]\times[-R,R]$. By the Arzel\`a--Ascoli theorem, for every sequence $\sigma_n\to\infty$, there is a subsequence  along which $u^{\sigma_n}$ converges uniformly on $[\delta,T]\times[-R,R]$. The pointwise limit identifies every such limit as $u^\infty$. Hence $u^\sigma\to u^\infty$ locally uniformly on $(0,\infty)\times\R$ as $\sigma\to\infty$, and $u^\sigma\le u^\infty\le\overline u$.

By \eqref{eq:reaction-bound} and \eqref{eq:finite-mass} we have
\begin{equation}\label{int-bd}
\begin{aligned}
\int_{\R}\bigl(u^\sigma+(u^\sigma)^m+|f(u^\sigma)|\bigr)(t,x)
\,\mathrm{d}x
&\le (1+K)\|u^\sigma(t,\cdot)\|_1
  \bigl(1+\|u^\sigma(t,\cdot)\|_\infty^{m-1}\bigr)\\
&\le C_T\bigl(1+t^{-(m-1)/(m+1)}\bigr) \mbox{ for } 0<t\leq T.
\end{aligned}
\end{equation}
As $\phi_\infty\in L^1(\R)$, the monotone convergence $\phi_\sigma\to\phi_\infty$ implies $\|\phi_\sigma-\phi_\infty\|_1\to0$ as $\sigma\to\infty$. Since the last bound in \eqref{int-bd}  is integrable in $t$ over $[0, T]$ for any given $T>0$ and $u^\sigma\to u^\infty$ locally uniformly on $(0,\infty)\times\R$, we can apply the dominated convergence theorem in the weak formulation for the equation satisfied by $u^\sigma$ to obtain, for every $\zeta\in C_c^\infty([0,\infty)\times\R)$, 
\[
\int_\R\phi_\infty(x)\zeta(0,x)\,\mathrm{d}x+
\int_0^\infty\int_\R
\bigl[u^\infty\zeta_t+(u^\infty)^m\zeta_{xx}+f(u^\infty)\zeta\bigr]
\,\mathrm{d}x\,\mathrm{d}t=0.
\]
Furthermore, by $u^\sigma\le u^\infty\le\overline u$,
\[
\begin{aligned}
\|u^\infty(t,\cdot)-\phi_\infty\|_1
&\le \|\overline u(t,\cdot)-\phi_\infty\|_1
+\|u^\sigma(t,\cdot)-\phi_\infty\|_1\\
&\le \|\overline u(t,\cdot)-\phi_\infty\|_1
+\|u^\sigma(t,\cdot)-\phi_\sigma\|_1
+\|\phi_\sigma-\phi_\infty\|_1.
\end{aligned}
\]
Letting $t\to0$, we obtain
\[
\limsup_{t\to 0}\|u^\infty(t,\cdot)-\phi_\infty\|_1
\le\|\phi_\sigma-\phi_\infty\|_1\to0\quad\text{as }\sigma\to\infty.
\]
Therefore $u=u^\infty$ is a very weak solution of
\[
\begin{cases}
u_t=[(u)^m]_{xx}+f(u),
& t>0,\quad x\in\R,\\
u(0,x)=\phi_\infty(x), & x\in\R.
\end{cases}
\]

Suppose first that $\sigma_c<\infty$ and choose $\hat\sigma>\sigma_c$. By Theorem~\ref{thm:sharp}, $u^{\hat\sigma}(t,\cdot)\to1$ locally uniformly. Hence
\[
\liminf_{t\to\infty}u^\infty(t,b+2L)
\ge \lim_{t\to\infty}u^{\hat\sigma}(t,b+2L)=1,
\]
so $u^\infty(T,b+2L)>0$ for some $T>0$.

Conversely, suppose that $u^\infty(T,b+2L)>0$ for some $T>0$. Since $u^\sigma\to u^\infty$ locally uniformly in $(0,\infty)\times \R$ as $\sigma\to\infty$, there exists $\sigma>0$ such that $u^\sigma(T,b+2L)>0$. By Lemma~\ref{lem:finite-time-spreading}, $u^\sigma$ spreads, and hence $\sigma_c<\infty$.
\end{proof}

\bigskip

\noindent{\bf
Declaration of Generative AI Use}\smallskip

The authors used ChatGPT to assist with language editing. All mathematical results and proofs are original
contributions of the authors, who take full responsibility for the content presented in
this manuscript.


\begin{thebibliography}{99}
\bibitem{AlfaroDucrotFaye2020}
M.~Alfaro, A.~Ducrot and G.~Faye,
\emph{Quantitative estimates of the threshold phenomena for propagation in reaction-diffusion equations},
SIAM J. Appl. Dyn. Syst. \textbf{19} (2020), 1291--1311.
\href{https://doi.org/10.1137/19M1292187}{doi:10.1137/19M1292187}.

\bibitem{AlfaroHamelRoques2024}
M.~Alfaro, F.~Hamel and L.~Roques,
\emph{Propagation or extinction in bistable equations: The non-monotone role of initial fragmentation},
Discrete Contin. Dyn. Syst. Ser. S \textbf{17} (2024), 1460--1484.
\href{https://doi.org/10.3934/dcdss.2023165}{doi:10.3934/dcdss.2023165}.

\bibitem{A}
S.~B. Angenent,  The zero set of a solution of a parabolic equation, J. Reine Angew. Math. {\bf 390} (1988), 79--96.

\bibitem{AronsonCrandallPeletier1982}
D.~G.~Aronson, M.~G.~Crandall and L.~A.~Peletier,
\emph{Stabilization of solutions of a degenerate nonlinear diffusion problem},
Nonlinear Anal. \textbf{6} (1982), 1001--1022.
\href{https://doi.org/10.1016/0362-546X(82)90072-4}{doi:10.1016/0362-546X(82)90072-4}.

\bibitem{AronsonWeinberger1978}
D.~G.~Aronson and H.~F.~Weinberger,
\emph{Multidimensional nonlinear diffusion arising in population genetics},
Adv. Math. \textbf{30} (1978), 33--76.
\href{https://doi.org/10.1016/0001-8708(78)90130-5}{doi:10.1016/0001-8708(78)90130-5}.


\bibitem{BenilanCrandallPierre1984}
P.~B\'enilan, M.~G.~Crandall and M.~Pierre,
\emph{Solutions of the porous medium equation in $\mathbb{R}^N$ under optimal conditions on initial values},
Indiana Univ. Math. J. \textbf{33} (1984), 51--87.
\href{https://iumj.s3-us-west-2.amazonaws.com/abstracts/33003_abs.pdf}{Online link}.

\bibitem{CaffarelliFriedman1979}
L.~A.~Caffarelli and A.~Friedman,
\emph{Continuity of the density of a gas flow in a porous medium},
Trans. Amer. Math. Soc. \textbf{252} (1979), 99--113.
\href{https://doi.org/10.1090/S0002-9947-1979-0534112-2}{doi:10.1090/S0002-9947-1979-0534112-2}.

\bibitem{ChasseigneVazquez2002}
E.~Chasseigne and J.~L.~V\'azquez,
\emph{Sets of admissible initial data for porous-medium equations with absorption},
Electron. J. Differential Equations, Conf. \textbf{8} (2002), 53--83.
\href{https://ejde.math.txstate.edu/conf-proc/08/c1/chasseigne.pdf}{Online link}.

\bibitem{ChenLouZhouGiletti2016}
X.~Chen, B.~Lou, M.~Zhou and T.~Giletti,
\emph{Long time behavior of solutions of a reaction-diffusion equation on unbounded intervals with Robin boundary conditions},
Ann. Inst. H. Poincar\'e C Anal. Non Lin\'eaire \textbf{33} (2016), 67--92.
\href{https://doi.org/10.1016/j.anihpc.2014.08.004}{doi:10.1016/j.anihpc.2014.08.004}.

\bibitem{dePabloVazquez1991}
A.~de Pablo and J.~L.~V\'azquez,
\emph{Travelling waves and finite propagation in a reaction-diffusion equation},
J. Differential Equations \textbf{93} (1991), 19--61.
\href{https://doi.org/10.1016/0022-0396(91)90021-Z}{doi:10.1016/0022-0396(91)90021-Z}.

\bibitem{DuGarrizQuiros2025}
Y.~Du, A.~G\'arriz and F.~Quir\'os,
\emph{Precise travelling-wave behaviour in problems with doubly nonlinear diffusion},
J. Eur. Math. Soc. (2025), published online first.
\href{https://doi.org/10.4171/JEMS/1590}{doi:10.4171/JEMS/1590}.

\bibitem{DuLou2015}
Y.~Du and B.~Lou,
\emph{Spreading and vanishing in nonlinear diffusion problems with free boundaries},
J. Eur. Math. Soc. \textbf{17} (2015), 2673--2724.
\href{https://doi.org/10.4171/JEMS/568}{doi:10.4171/JEMS/568}.

\bibitem{DuMatano2010}
Y.~Du and H.~Matano,
\emph{Convergence and sharp thresholds for propagation in nonlinear diffusion problems},
J. Eur. Math. Soc. \textbf{12} (2010), 279--312.
\href{https://doi.org/10.4171/JEMS/198}{doi:10.4171/JEMS/198}.

\bibitem{DuQuirosZhou2020}
Y.~Du, F.~Quir\'os and M.~Zhou,
\emph{Logarithmic corrections in Fisher--KPP type porous medium equations},
J. Math. Pures Appl. \textbf{136} (2020), 415--455.
\href{https://doi.org/10.1016/j.matpur.2019.12.008}{doi:10.1016/j.matpur.2019.12.008}.

\bibitem{FifeMcLeod1977}
P.~C.~Fife and J.~B.~McLeod,
\emph{The approach of solutions of nonlinear diffusion equations to travelling front solutions},
Arch. Ration. Mech. Anal. \textbf{65} (1977), 335--361.
\href{https://doi.org/10.1007/BF00250432}{doi:10.1007/BF00250432}.

\bibitem{Garriz2020}
A.~G\'arriz,
\emph{Propagation of solutions of the porous medium equation with reaction and their travelling wave behaviour},
Nonlinear Anal. \textbf{195} (2020), 111736.
\href{https://doi.org/10.1016/j.na.2019.111736}{doi:10.1016/j.na.2019.111736}.

\bibitem{Kanel1964}
Ya.~I.~Kanel',
\emph{Stabilization of the solutions of the equations of combustion theory with finite initial functions},
Mat. Sb. (N.S.) \textbf{65(107)} (1964), 398--413.
\href{https://www.mathnet.ru/eng/sm4486}{Math-Net.Ru: sm4486}.

\bibitem{LZ}
B.~Lou and M.~Zhou,
\emph{Convergence of solutions of the porous medium equation with reactions},
J. Eur. Math. Soc. \textbf{28} (2026), 2945--3009.
\href{https://doi.org/10.4171/JEMS/1531}{doi:10.4171/JEMS/1531}.

\bibitem{Nadin2026}
G.~Nadin,
\emph{On the instability of threshold solutions of reaction-diffusion equations, and applications to optimization problems},
SIAM J. Math. Anal. \textbf{58} (2026), 2613--2634.
\href{https://doi.org/10.1137/23M1622568}{doi:10.1137/23M1622568}.

\bibitem{Polacik2011}
P.~Pol\'a\v{c}ik,
\emph{Threshold solutions and sharp transitions for nonautonomous parabolic equations on $\R^N$},
Arch. Ration. Mech. Anal. \textbf{199} (2011), 69--97.
\href{https://doi.org/10.1007/s00205-010-0316-8}{doi:10.1007/s00205-010-0316-8}.

\bibitem{V}
J.~L.~V\'azquez,
\emph{The porous medium equation: Mathematical theory},
Oxford Mathematical Monographs, Oxford University Press, Oxford, 2007.

\bibitem{Zlatos2006}
A.~Zlato\v{s},
\emph{Sharp transition between extinction and propagation of reaction},
J. Amer. Math. Soc. \textbf{19} (2006), 251--263.
\href{https://doi.org/10.1090/S0894-0347-05-00504-7}{doi:10.1090/S0894-0347-05-00504-7}.
\end{thebibliography}
\end{document}